\documentclass[11pt,a4paper]{article}
\usepackage[margin=30mm,top=27mm,bottom=29mm]{geometry}
\usepackage[T1]{fontenc}
\usepackage{lmodern,amsmath,amssymb,amsthm,microtype}
\usepackage[hidelinks]{hyperref}
\newtheorem{theorem}{Theorem}
\newtheorem{proposition}[theorem]{Proposition}
\newtheorem{corollary}[theorem]{Corollary}
\newcommand{\E}{\mathbb E}
\newcommand{\Prob}{\mathbb P}
\newcommand{\cP}{\mathcal P}
\newcommand{\R}{\mathbb R}
\newcommand{\dd}{\,d}
\newcommand{\e}{\mathrm e}

\title{\bfseries Linear extensions of random interval orders}

\author{Samuel Nicolay\\{\small Universit\'e de Li\`ege}}
\date{}
\begin{document}
\maketitle
\begin{abstract}
Let $V_n$ be the fraction of permutations that respect the order of $n$ random intervals. For intervals spanned by independent uniform endpoints we prove that $V_n^{1/n}\to1/4$ almost surely, answering a question of McDiarmid, Penman and Iliopoulos. In contrast, $(\E V_n)^{1/n}\to1/2$. We determine the exponential rates of all real moments, prove a large deviation principle for $n^{-1}\log V_n$ and obtain a sharp equivalent for $\E V_n$. The proof starts with a covering of the order polytope by boxes. For i.i.d.\ closed intervals of arbitrary law this gives variational formulas for the almost sure limit of $n^{-1}\log V_n$ and the moment rates. With uniform endpoints the formulas reduce to logarithmic and Riesz energies on a segment.
\end{abstract}

\noindent\textbf{2020 Mathematics Subject Classification.}
Primary 06A07; Secondary 05A16, 60C05, 60F10, 31A15.

\medskip
\noindent\textbf{Keywords.}
Random interval orders, linear extensions, order polytopes, variational principles, logarithmic energy, Riesz energy, moment asymptotics, large deviations.

\section{Introduction}
Suppose that $n$ events are each known to have occurred within a given time interval. One event must precede another if its interval ends before the other begins. What fraction of the $n!$ possible orderings respect all these constraints?

Let $(X_i,Y_i)_{i\ge1}$ be independent uniform points of $[0,1]^2$ and let $I_i=[L_i,R_i]$ be the interval with endpoints $X_i,Y_i$. Define the partial order $P_n$ on $[n]=\{1,\ldots,n\}$ by $i\prec j$ if $R_i<L_j$. Writing $e(P_n)$ for the number of linear extensions, the fraction in question is $V_n=e(P_n)/n!$. McDiarmid, Penman and Iliopoulos \cite[Theorem~11]{MPI} proved that $V_n=2^{-\Theta(n)}$ with high probability. They ask whether $V_n^{1/n}$ converges in probability to a constant $c>0$ and observe that their proof gives $c\ge 2^{-6}$ if the limit exists.

We prove almost sure convergence and determine the exact value $c=2^{-2}=1/4$. The mean satisfies $(\E V_n)^{1/n}\to1/2$. To see why these rates can differ, observe that with probability $2^{-n}$ every interval contains $1/2$. Then $P_n$ is an antichain and $V_n=1$. This event alone accounts for the exponential rate of $\E V_n^p$ for every $p\ge1$. All logarithms are natural.

\begin{theorem}\label{main}
Put $Z_n=n^{-1}\log V_n$. Almost surely, $V_n^{1/n}\to1/4$. For every real $p$, the limit $\Lambda(p)=\lim_{n\to\infty}n^{-1}\log\E V_n^p$ exists and satisfies
\begin{equation}\label{spectrum}
\Lambda(p)=
\begin{cases}
+\infty,&p\le-1,\\[2pt]
\displaystyle\log\frac{\Gamma((1+p)/2)\Gamma(1-p/2)}
{2^p\sqrt{\pi}},&-1<p<1,\\[4pt]
-\log 2,&p\ge1.
\end{cases}
\end{equation}
The variables $Z_n$ satisfy a large deviation principle with speed $n$ and good rate function $I(x)=\sup_{p>-1}\{px-\Lambda(p)\}$. The mean satisfies
\begin{equation}\label{sharp}
 \E V_n\sim \frac{\e^{-2}(\pi/2)^{1/3}}{\sqrt{3\pi}}\,n^{-5/6}2^{-n}\exp\!\bigl(3(\pi^2n/4)^{1/3}\bigr).
\end{equation}
\end{theorem}

Since $1/n!\le V_n\le1$, every real moment is finite for fixed $n$. For $p\le-1$, the equality $\Lambda(p)=+\infty$ means that $\E V_n^p$ grows faster than any exponential in $n$.

Theorem~\ref{main} holds whenever the endpoints are i.i.d.\ with a common atomless law on $\R$. Indeed, applying its distribution function to all endpoints gives independent uniform random variables. Almost surely their values are pairwise distinct, so the transformation preserves all comparisons simultaneously and hence the entire sequence $(V_n)_{n\ge1}$.

The main geometric observation is that each probability measure $\mu$ on the time axis determines a box in Stanley's order polytope \cite{Stanley}, with side lengths $\mu(I_1),\ldots,\mu(I_n)$. These boxes cover the polytope. The family is generally infinite, but at any fixed resolution a finite family of enlarged boxes suffices, independently of the sample size. As a result the almost sure limit of $n^{-1}\log V_n$ is the largest possible value of $\E\log\mu(I_1)$. For uniform endpoints, if $F$ is the distribution function of $\mu$, then $\mu(I_1)=|F(X_1)-F(Y_1)|$ almost surely. As $F$ varies, the law of $F(X_1)$ ranges over all probability measures on $[0,1]$. The constant $1/4$ is therefore the logarithmic capacity of that interval.

The same covering determines positive moments. For negative moments each fixed measure gives an upper bound on $\E V_n^p$ because taking a negative power reverses the volume inequality. For the lower bound we change the sampling law using a minimizer of a regularized energy. Under this new law the almost sure result supplies the missing inequality. The change from maximization to minimization at $p=0$ agrees with the change of sign of the Riesz exponent in the classical equilibrium problem \cite{CL}. A second change occurs at $p=1$, where $\Lambda$ is differentiable but its second derivative jumps.

For background on linear extensions, including extremal questions and random orders, see Chan and Pak \cite{CP}. The general model of Theorem~\ref{general} samples intervals from a probability law on the triangle of ordered endpoints. Janson \cite[Theorem~4.1]{J} showed that every interval order limit admits such a representation. The probability law on intervals in this representation is fixed. The measure $\mu$ on points in our variational formulas is chosen by optimization.

Let $G_n$ be the comparability graph of $P_n$ and let $H$ denote graph entropy for the uniform distribution on the vertices. The bounds of Kahn and Kim \cite{KK} and the entropy identity for perfect graphs (see \cite[Lemmas~1 and~2 in the arXiv version]{CFJJM}) give
\[
\log e(P_n)\le nH(\overline G_n)\le\log e(P_n)+n,\qquad
H(G_n)+H(\overline G_n)=\log n.
\]
By Stirling's formula, the term of order $n$ is precisely where the constant in the question of McDiarmid et al.\ enters. The bounds above leave a gap of that order. For i.i.d.\ intervals with finite limiting entropy, Corollary~\ref{entropycor} gives the sharper relation
\[
 \log e(P_n)=\log(n!)-nH(G_n)+o(n)\qquad\text{almost surely}.
\]
Proposition~\ref{graphon} identifies the limiting entropy using the graphon bounds of Harangi, Niu and Bai \cite{HNB}. The argument for the moment formulas is independent of this interpretation.

Section~\ref{uniform} evaluates the variational problems for uniform endpoints, and Section~\ref{deviations} derives the large deviation principle. In Section~\ref{mean} we derive the generating function of the means (Proposition~\ref{series}) and use the saddle point method to obtain \eqref{sharp}.

\section{A variational principle for arbitrary interval laws}
Let $\nu$ be any Borel probability on $\Delta=\{(l,r):0\le l\le r\le1\}$, identified with the closed subintervals of $[0,1]$. Take an i.i.d.\ sequence of intervals of law $\nu$. Let $\cP$ be the weakly compact space of Borel probabilities on $[0,1]$. For $\mu\in\cP$ write $h_\mu(J)=\mu(J)$. We use $\log 0=-\infty$ and $0^p=+\infty$ for $p<0$.

\begin{theorem}\label{general}
For every such $\nu$, almost surely,
\begin{equation}\label{as}
 \lim_{n\to\infty} Z_n=\max_{\mu\in\cP}\int\log h_\mu\dd\nu .
\end{equation}
For $p\ne0$ one has
\begin{equation}\label{mom}
 \lim_{n\to\infty}(\E V_n^p)^{1/n}=
 \begin{cases}
 \displaystyle\max_{\mu\in\cP}\int h_\mu^p\dd\nu,&p>0,\\[3pt]
 \displaystyle\min_{\mu\in\cP}\int h_\mu^p\dd\nu,&p<0 .
\end{cases}
\end{equation}
For $p\ge1$ this value is $\max_{t\in[0,1]}\nu\{J:t\in J\}$.
\end{theorem}

\subsection{Covering the order polytope}
For a deterministic family of intervals the order polytope
\[
 \mathcal O=\{z\in[0,1]^n:z_i\le z_j\text{ if }i\prec j\}
\]
has volume $V_n$, by partitioning the cube into simplices according to the order of its coordinates \cite[Corollary~4.2]{Stanley}. In fact,
\begin{equation}\label{boxes}
\mathcal O=\bigcup_{\mu\in\cP} \prod_{i=1}^n[\mu([0,L_i)),\mu([0,R_i])].
\end{equation}
Indeed, $R_i<L_j$ implies $[0,R_i]\subset[0,L_j)$. Conversely, for $z\in\mathcal O$, take the distribution function $F(t)=\max(\{z_j:R_j\le t\}\cup\{0\})$ for $0\le t<1$, with $F(1)=1$. Then
\[
 F(L_i-)\le z_i\le F(R_i),
\]
with $F(0-)=0$. This also covers coincident endpoints and singleton intervals.

Let $J_m$ denote $J$ rounded outwards to the grid $2^{-m}\mathbb Z\cap[0,1]$ and set $h_{\mu,m}(J)=\mu(J_m)+2^{-m}$. For every $m\ge1$ there is a finite set $D_m\subset\cP$, independent of $n$ and the sample, such that for every $\mu\in\cP$
\begin{equation}\label{cover}
\prod_i h_\mu(I_i)\le V_n\le |D_m| \max_{\lambda\in D_m}\prod_i h_{\lambda,m}(I_i).
\end{equation}
To see this, record both $\mu([0,t))$ and $\mu([0,t])$ at every grid point. These vectors form a bounded subset of a finite-dimensional space. Choose a finite $2^{-m-1}$-net in the sup norm with centres in this subset. For each centre choose one probability measure realizing it and let $D_m$ consist of these measures. Rounding the intervals outwards enlarges each box in \eqref{boxes}. Replacing its vector by a net point and extending each coordinate interval by $2^{-m-1}$ on both sides still covers the original box. The resulting side lengths are $h_{\lambda,m}(I_i)$, proving \eqref{cover}.

\subsection{The almost sure limit and positive moments}\label{pos}
For each closed $J$, the function $\mu\mapsto\mu(J)$ is upper semicontinuous. Thus for $\phi=\log$ or $\phi(t)=t^p$, $p>0$, the functions $\mu\mapsto\int\phi(h_{\mu,m})\dd\nu$ are upper semicontinuous and decrease to $\int\phi(h_\mu)\dd\nu$. Their maxima decrease to the maximum of the limit. Indeed, take a converging subsequence of maximizers and bound the objectives from above by each fixed earlier objective before passing to the limit.

Taking logarithms in \eqref{cover} and applying the strong law to the finitely many upper bounds at each $m$ gives, on one event of probability one,
\[
 \limsup_n Z_n\le\max_{\lambda\in\cP}\int\log h_{\lambda,m}\dd\nu
 \quad(m\ge1).
\]
Let $m\to\infty$. A maximizing measure in \eqref{as} gives the reverse inequality by the strong law whenever the maximum is finite. Otherwise the upper bound suffices. For $p>0$, independence and \eqref{cover} give
\[
 \biggl(\int h_\mu^p\dd\nu\biggr)^n
 \le \E V_n^p\le
 |D_m|^{p+1}\biggl(\max_{\lambda\in\cP} \int h_{\lambda,m}^p\dd\nu\biggr)^n .
\]
Taking $n$th roots and sending first $n$, then $m$, to infinity proves the positive part of \eqref{mom}. For $p\ge1$, use $h_\mu^p\le h_\mu$ and integrate first in $J$. A point mass at a maximizer of the upper semicontinuous coverage function gives equality.

\subsection{Negative moments}
Fix $p<0$. The left side of \eqref{cover} immediately gives
\[
 \limsup_n(\E V_n^p)^{1/n}\le\inf_\mu\int h_\mu^p\dd\nu.
\]
For the reverse inequality, fix $\varepsilon>0$. For each closed interval $J$, the function $\mu\mapsto(h_\mu(J)+\varepsilon)^p$ is lower semicontinuous since $p<0$. By Fatou's lemma the integral $\int(h_\mu+\varepsilon)^p\dd\nu$ is lower semicontinuous as well, even for $\varepsilon=0$ if we allow infinite values. Compactness of $\cP$ therefore gives a minimizer $\mu_\varepsilon$. Set
\[
 g=h_{\mu_\varepsilon}+\varepsilon,\qquad K_\varepsilon=\int g^p\dd\nu,\qquad \dd\nu_\varepsilon=K_\varepsilon^{-1}g^p\dd\nu .
\]
For $\lambda\in\cP$, differentiate the objective along $(1-t)\mu_\varepsilon+t\lambda$ at $t=0+$. The absolute derivative of the integrand is bounded by $|p|\varepsilon^{p-1}$, so differentiation under the integral is valid. Minimality gives $p\int g^{p-1}(h_\lambda-h_{\mu_\varepsilon})\dd\nu\ge0$. Since $p<0$,
\[
 \int\frac{h_\lambda}{g}\dd\nu_\varepsilon
 \le\int\frac{h_{\mu_\varepsilon}}g\dd\nu_\varepsilon\le1.
\]
Jensen's inequality therefore yields $\sup_\lambda\int\log h_\lambda\dd\nu_\varepsilon \le\int\log g\dd\nu_\varepsilon$. Under the product law with marginal $\nu_\varepsilon$, \eqref{as} and the strong law imply
\[
 \limsup_n\frac1n\log\frac{V_n}{\prod_{i=1}^n g(I_i)}\le0
 \qquad\text{almost surely}.
\]
Since $\varepsilon\le g\le1+\varepsilon$, the two one-interval laws are equivalent. On the first $n$ coordinates the change of measure gives
\[
\E_\nu V_n^p=K_\varepsilon^n\E_{\nu_\varepsilon}\left[\left(\frac{V_n}{\prod_i g(I_i)}\right)^p\right].
\]
For $\eta>0$, let $A_n$ be the event that the ratio in parentheses is at most $\e^{n\eta}$. The almost sure upper bound implies that $\mathbf 1_{A_n}\to1$ almost surely under the tilted law. Hence $\Prob_{\nu_\varepsilon}(A_n)\to1$ and its $n$th root tends to one. Since $p<0$, on $A_n$ the $p$th power of the ratio is at least $\e^{np\eta}$. Taking $n$th roots, passing to the lower limit as $n\to\infty$ and then letting $\eta\downarrow0$ gives
\[
 \liminf_n(\E_\nu V_n^p)^{1/n}\ge K_\varepsilon.
\]

As $\varepsilon\downarrow0$, the minima $K_\varepsilon$ increase and are bounded above by $\min_\mu\int h_\mu^p\dd\nu$ in the extended reals. Choose $\varepsilon_j\downarrow0$ along which $\mu_{\varepsilon_j}\Rightarrow\mu_*$. For each fixed $\delta>0$ and all $j$ with $\varepsilon_j\le\delta$,
\[
 K_{\varepsilon_j}\ge
 \int(h_{\mu_{\varepsilon_j}}+\delta)^p\dd\nu .
\]
By lower semicontinuity, $\lim_j K_{\varepsilon_j}\ge \int(h_{\mu_*}+\delta)^p\dd\nu$. Letting $\delta\downarrow0$ by monotone convergence proves equality with the unregularized minimum, even if it is infinite. This proves Theorem~\ref{general}.

\subsection{The entropy of the comparability graph}\label{entropy}
For a graph $G$ on $[n]$, write $\operatorname{STAB}(G)$ for the convex hull of the incidence vectors of its independent sets. Its entropy for the uniform distribution is
\[
 H(G)=\min_{u\in\operatorname{STAB}(G)} -\frac1n\sum_{i=1}^n\log u_i .
\]
For the comparability graph $G_n$ of $P_n$, an independent set is a family of pairwise intersecting intervals. Such a family has a common point. Thus every independent set is contained in some $\{i:t\in I_i\}$. Enlarging each set in a convex combination to one of this form can only decrease the objective. Conversely the vector $(\mu(I_i))_{i=1}^n$ is the expectation of the incidence vector of $\{i:t\in I_i\}$ for $t$ of law $\mu$. This expectation is a finite convex combination since at most $2^n$ distinct sets occur. Hence
\begin{equation}\label{finiteentropy}
\e^{-nH(G_n)}=\max_{\mu\in\cP}\prod_{i=1}^n\mu(I_i).
\end{equation}
The right-hand side is the largest box volume in \eqref{boxes}.

\begin{corollary}\label{entropycor}
Almost surely $H(G_n)\to H_\nu$, where
\[
 H_\nu=-\max_{\mu\in\cP}\int\log h_\mu\dd\nu
\]
may be infinite. If $H_\nu<\infty$, then almost surely
\[
 \log e(P_n)=\log(n!)-nH(G_n)+o(n).
\]
\end{corollary}
\begin{proof}
By \eqref{finiteentropy} and \eqref{boxes}, $-H(G_n)\le Z_n$. Since $Z_n\to-H_\nu$ almost surely by \eqref{as}, this settles the case $H_\nu=\infty$. Otherwise choose a maximizing $\mu_*$ in \eqref{as}. The strong law gives, almost surely,
\[
 -H(G_n)\ge\frac1n\sum_{i=1}^n\log h_{\mu_*}(I_i) \to -H_\nu .
\]
Thus $Z_n+H(G_n)\to0$, proving the expansion.
\end{proof}

On $(\Delta,\nu)$ consider $W(J,K)=\mathbf 1_{\{J\cap K=\varnothing\}}$. A measurable family $A$ belongs to the system $\mathcal I(W)$ of independent sets if $W=0$ almost everywhere on $A\times A$. For $0<\alpha<1$ let $N_m(\alpha)$ be the minimum number of products of $m$ such sets covering at least $\alpha$ of the mass of $\nu^{\otimes m}$, with value $+\infty$ if no finite cover suffices. In \cite[Definition~2.3]{HNB} the parameter is the proportion $1-\alpha$ that may remain uncovered. All references to numbered results and definitions in \cite{HNB} follow the arXiv version.

\begin{proposition}\label{graphon}
For every Borel probability measure $\nu$ on $\Delta$ and every $0<\alpha<1$,
\[
 \lim_{m\to\infty}\frac{1}{m}\log N_m(\alpha)=H_\nu.
\]
In particular, the graphon entropy is $\log 4$ for independent uniform endpoints.
\end{proposition}
\begin{proof}

For each $t\in[0,1]$, the set $S_t=\{J\in\Delta:t\in J\}$ belongs to $\mathcal I(W)$. Conversely, if $A\in\mathcal I(W)$ has positive measure, let $K_A$ be the support of $\nu$ restricted to $A$. If two intervals in $K_A$ were separated by a distance $d>0$, varying their endpoints by less than $d/2$ would keep them disjoint. The corresponding neighborhoods have positive restricted measure, contradicting independence. Thus $\sup_{[l,r]\in K_A}l\le\inf_{[l,r]\in K_A}r$. Any $t$ between these bounds satisfies $K_A\subset S_t$, so $\nu(A\setminus S_t)=0$.

We apply the bounds of \cite[Theorem~2.10]{HNB}. For the upper bound we may restrict the covering sets to the subsystem $\mathcal S=\{S_t:t\in[0,1]\}$, since this can only increase the covering number. The parametrization $t\mapsto S_t$ is injective since $[t,t]\in S_s$ exactly when $s=t$. Equip $\mathcal S$ with the Borel structure transported by the bijection $t\mapsto S_t$. Under this identification the incidence set $\{(S,J)\in\mathcal S\times\Delta:J\in S\}$ corresponds to the closed set
\[
 \{(t,(l,r))\in[0,1]\times\Delta:l\le t\le r\}.
\]
Thus the pushforward of $\mu$ under $t\mapsto S_t$ is compatible with $\nu$ in the sense of \cite[Definition~2.6]{HNB}. The mean indicator $h_\mu(J)=\mu\{t:J\in S_t\}$ thus belongs to $\mathrm{VP}_{\mathrm{full}}(\mathcal S,\nu)$. This gives
\[
 \limsup_m m^{-1}\log N_m(\alpha)\le-\int\log h_\mu\dd\nu
\]
for every $\mu$.

For the lower bound one may use $-\int\log b\dd\nu$ whenever $0<b\le1$ and $\int_A b^{-1}\dd\nu\le1$ for every $A\in\mathcal I(W)$. By the containment just proved, it suffices to check this on the $S_t$. Choose $\mu_\varepsilon$ maximizing $\int\log(h_\mu+\varepsilon)\dd\nu$ and set $g=h_{\mu_\varepsilon}+\varepsilon$. Differentiating towards $\delta_t$ gives
\[
 \int_{S_t}g^{-1}\dd\nu\le \int h_{\mu_\varepsilon}g^{-1}\dd\nu
 =\int(1-\varepsilon/g)\dd\nu\le (1+\varepsilon)^{-1},
\]
since $g\le1+\varepsilon$. Thus $b=g/(1+\varepsilon)$ is admissible. As $\varepsilon\downarrow0$ the lower bounds tend to $H_\nu$ by the compactness argument of Section~\ref{pos}. This proves the limit without any finite colouring assumption. For uniform endpoints, \eqref{as} and the almost sure limit in Theorem~\ref{main}, established independently in Section~\ref{uniform}, give $H_\nu=\log 4$.
\end{proof}

\section{Evaluation for uniform endpoints}\label{uniform}
Let $F$ be the distribution function of $\mu$. Since its atoms form a countable set, $h_\mu(I_1)=|F(X_1)-F(Y_1)|$ almost surely. The law $\rho$ of $F(X_1)$ ranges over $\cP$. Indeed a quantile function of any prescribed $\rho$ can be made right continuous on $[0,1)$ and set equal to one at $1$ without changing its law under uniform sampling. The variational problems now involve
\[
 \iint \phi(|s-t|)\dd\rho(s)\dd\rho(t),
 \qquad \phi(r)=\log r\ \text{or}\ r^p .
\]

\subsection{The equilibrium calculation}
The classical formulas for a segment are given in \cite[Appendix~A]{CL} on $[-1,1]$ with Riesz exponent $-p$. We give a direct argument on $[0,1]$ to treat the two signs and the logarithmic limit together. For $-1<p<1$ put $a=(1-p)/2$,
\[
 d\rho_p(t)=\frac{[t(1-t)]^{a-1}}{B(a,a)}\dd t,\qquad
 C(p)=\frac{\Gamma((1+p)/2)\Gamma(1-p/2)}{2^p\sqrt{\pi}}.
\]
We first show that for every $x\in[0,1]$,
\begin{equation}\label{const}
 \int |x-t|^p\dd\rho_p(t)=C(p).
\end{equation}
For $0<p<1$ the derivative in $0<x<1$ of the left side equals $p[J(x)-J(1-x)]/B(a,a)$, where
\[
 J(x)=\int_0^x(x-t)^{p-1}[t(1-t)]^{a-1}\dd t =[x(1-x)]^{-a}B(a,p).
\]
The derivative follows by splitting at $x$ and using local integrability of the differentiated kernel and smoothness of the density near $x$. The substitution $u=(1-x)t/[x(1-t)]$ gives the last equality. Thus the potential is constant, by continuity also at the endpoints. At zero it equals $B(a+p,a)/B(a,a)=C(p)$ by duplication.

For fixed $x$, both sides of \eqref{const} are holomorphic in $-1<\Re p<1$. Indeed the local exponents of the integrand are $p$ at an interior $x$ and $-(1+p)/2$ at the endpoints. When $x$ is an endpoint the combined exponent there is $(p-1)/2$. Their real parts stay uniformly above $-1$ on compact substrips. This gives \eqref{const} throughout the strip. Differentiating at zero, the derivative of the normalized density integrates to zero, so
\[
\int\log|x-t|\dd\rho_0(t)=C'(0)=-\log4 .
\]

To prove extremality, let $k_p(r)=(r^p-1)/p$ for $p\ne0$ and $k_0(r)=\log r$. In each case we must maximize the $k_p$-energy. For $0<r\le1$,
\[
k_p(r)=\frac1{\Gamma(1-p)} \int_0^\infty(\e^{-u}-\e^{-ur})u^{-1-p}\dd u .
\]
This follows by integrating the Laplace representation of $r^{p-1}$ from $1$ to $r$, and extends to zero by monotonicity. For $u>0$ the kernel $\e^{-u|x-y|}$ is positive semidefinite, since
\[
 \e^{-u|x-y|}=2u\int_{-\infty}^{\min(x,y)} \e^{-u(x-v)}\e^{-u(y-v)}\dd v .
\]
Let $k_p^{(N)}$ denote the integral for $k_p$ truncated to $[1/N,N]$, including the normalization. Its quadratic form on $\rho-\rho_p$ is nonpositive for any probability $\rho$, as the constant term cancels. For $0\le r\le1$ we have $\e^{-u}\le\e^{-ur}$, so $-k_p^{(N)}(r)\uparrow-k_p(r)$. Expanding the quadratic form and applying monotone convergence to each of the three integrals gives
\begin{align*}
 \lefteqn{\iint k_p(|x-y|)\dd\rho(x)\dd\rho(y)}&\\
 &\le 2\iint k_p(|x-y|)\dd\rho(x)\dd\rho_p(y) -\iint k_p(|x-y|)\dd\rho_p(x)\dd\rho_p(y).
\end{align*}
Both terms on the right involve the same finite constant potential. This proves optimality and yields the almost sure limit $1/4$ and \eqref{spectrum} for $-1<p<1$. The optimizing measure in the original interval problem has distribution function equal to the quantile of $\rho_p$.

For $p\ge1$ the maximum coverage is $\max_t2t(1-t)=1/2$. For $p\le-1$ every probability $\rho$ on $[0,1]$ has infinite power energy. Indeed, for independent $S,T$ of law $\rho$, partition the segment into $m=\lceil1/r\rceil$ equal cells, assigning boundary points to just one cell. For $0<r\le1$, Cauchy--Schwarz gives $\Prob(|S-T|\le r)\ge1/m\ge r/2$ by considering pairs in the same cell. Hence
\[
 \E|S-T|^p\ge\E|S-T|^{-1} =1+\int_0^1\Prob(|S-T|\le r)\frac{\dd r}{r^2}=+\infty .
\]
This completes the proof of \eqref{spectrum}.

\section{Large deviations}\label{deviations}
On $(-1,1)$, writing $\psi$ and $\psi_1$ for the digamma and trigamma,
\begin{align*}
 \Lambda'(p)&=\tfrac12\psi((1+p)/2)-\tfrac12\psi(1-p/2)-\log2,\\
 \Lambda''(p)&=\tfrac14\psi_1((1+p)/2)+\tfrac14\psi_1(1-p/2)>0 .
\end{align*}
The derivative increases from $-\infty$ to $0$, with $\Lambda'(0)=-\log4$. At $1$ the derivative is continuous but $\Lambda''(1-)=\pi^2/6$ and $\Lambda''(1+)=0$. For $x<0$ there is exactly one $p_x\in(-1,1)$ with $\Lambda'(p_x)=x$. Hence
\[
 I(x)=\begin{cases}
 p_x x-\Lambda(p_x),&x<0\\
 \log2,&x=0\\
 +\infty,&x>0
\end{cases}.
\]
This lower semicontinuous function has compact sublevel sets since any fixed $p\in(-1,0)$ gives $I(x)\ge px-\Lambda(p)\to\infty$ as $x\to-\infty$.

By \eqref{spectrum}, $\Lambda$ is lower semicontinuous and finite in a neighbourhood of zero. It is differentiable throughout the interior $(-1,\infty)$ of its effective domain, including at $p=1$, and $\Lambda'(p)\to-\infty$ as $p\downarrow-1$. Thus $\Lambda$ is essentially smooth. The G\"artner--Ellis theorem \cite[Theorem~2.3.6(c)]{DZ} gives the large deviation principle in Theorem~\ref{main} with good rate function $I$.

At the boundary $x=0$ we can compute the probability exactly. The event $Z_n=0$ occurs precisely when $P_n$ is an antichain, or equivalently when all intervals share a point. This happens if and only if the first $n$ positions in the random ordering of the $2n$ endpoints contain one endpoint of each pair. Consequently
\[
 \Prob(Z_n=0)=\frac{2^n}{\binom{2n}{n}}\sim\sqrt{\pi n}\,2^{-n}.
\]

It follows from the large deviation principle and the exact boundary probability that the logarithmic rate of $\Prob(Z_n\le x)$ for $x<-\log4$ and of $\Prob(Z_n\ge x)$ for $-\log4<x\le0$ is $-I(x)$. Taylor expansion at $0$ and at $1$ from the left gives
\[
 I(-\log4+h)=\frac{3h^2}{\pi^2}+O(|h|^3),\qquad
 I(-h)=\log2-h+\frac{3h^2}{\pi^2}+O(h^3)\quad(h\downarrow0).
\]
The first expansion holds for either sign of $h$. At the opposite end,
\[
 \Lambda(-1+u)=\log(2/u)+O(u)
\]
gives $I(x)=-x-\log(2|x|)-1+o(1)$ as $x\to-\infty$.

\section{An exact series and a sharp estimate for the mean}\label{mean}

\begin{proposition}\label{series}
For independent uniform endpoints and $0\le z<2$, we have
\begin{equation}\label{gen}
 \sum_{n\ge0}(\E V_n)z^n=\exp\!\left(2\sqrt{\frac{z}{2-z}}\arctan\sqrt{\frac{z}{2-z}}\right),
 \qquad V_0=1 .
\end{equation}
In particular,
\[
 \sum_{n\ge0}\E V_n=\e^{\pi/2}.
\]
\end{proposition}

\begin{proof}
By exchangeability $\E V_n$ is the probability that the decreasing permutation is a linear extension. This requires $L_j\le R_i$ whenever $i<j$. Read the intervals in increasing index order, starting with threshold $x=1$ and updating $x$ to $\min(x,R_j)$ after each success $L_j\le x$. The probability $q_n(x)$ of surviving $n$ further trials satisfies $q_0=1$ and
\[
 q_{n+1}(x)=2x(1-x)q_n(x)+\int_0^x 2tq_n(t)\dd t .
\]
A pair straddling $x$ leaves it unchanged and a pair below $x$ replaces it by its maximum. For $0\le z<1$ put $\mathcal F(x,z)=\sum_{n\ge0}q_n(x)z^n$. The recurrence gives
\[
 [1-2zx(1-x)]\mathcal F(x,z)=1+2z\int_0^x t\mathcal F(t,z)\dd t.
\]
Thus $\mathcal F(0,z)=1$ and $\partial_x\log\mathcal F=2z(1-x)/(1-2zx(1-x))$. Integration and symmetry give
\[
 \mathcal G(z):=\mathcal F(1,z)=\exp\!\left(\int_0^1\frac{z\dd x}{1-2zx(1-x)}\right).
\]
The denominator can vanish for $x\in[0,1]$ only when $z=1/(2x(1-x))\in[2,\infty)$. On compact subsets of the slit plane it is bounded away from zero uniformly in $x$. Thus $\mathcal G$ is holomorphic there. The integral diverges as $z\uparrow2$, so $2$ is the only singularity on $|z|=2$. Evaluating the integral gives \eqref{gen} for $0\le z<2$. Setting $z=1$ gives the stated sum.
\end{proof}

\begin{proof}[Proof of \eqref{sharp}]
Set $\mathcal H(w)=\mathcal G(2w)$ and let $L(w)$ be the integral defining its logarithm. For some fixed $s_0>0$ we have, uniformly for $\Re s>0$ and $|s|\le s_0$,
\begin{equation}\label{local}
 L(\e^{-s})=\pi s^{-1/2}-2+O(|s|^{1/2}).
\end{equation}
Indeed, with $v=(\e^s-1)^{1/2}$ on the principal branch, the left side is $(\pi-2\arctan v)/v$ by analytic continuation from $s>0$. Taking $s_0$ sufficiently small gives $v=s^{1/2}(1+O(|s|))$ and $\arctan v=v+O(|v|^3)$ uniformly there. Put $a=(\pi/(2n))^{2/3}$, so $n=\pi/(2a^{3/2})$. Cauchy's integral formula on $|w|=\e^{-a}$ gives
\[
 [w^n]\mathcal H(w)=\frac{1}{2\pi}\int_{-\pi}^{\pi} \exp(L(\e^{-a-i\theta})+n(a+i\theta))\dd\theta .
\]
For $|\theta|\le b=a^{5/4}\log(1/a)$, Taylor expansion in \eqref{local} gives the exponent
\[
 3na-2-\frac{3\pi\theta^2}{8a^{5/2}} +O(a^{1/2}+a^{-7/2}b^3).
\]
The cubic remainder satisfies $a^{-7/2}b^3=a^{1/4}\log^3(1/a)\to0$, so the error is uniformly $o(1)$. Since $b/a^{5/4}\to\infty$, the central contribution is asymptotic to $\e^{3na-2}\sqrt{a/(3\pi n)}$.

To bound the other arcs, note that for some $c>0$ and all real $u$,
\[
1-\Re(1+iu)^{-1/2}\ge 1-(1+u^2)^{-1/4}
\ge c\min(u^2,1).
\]
For $b\le|\theta|\le\delta$ with fixed $0<\delta<s_0/2$, \eqref{local} bounds the real part of the exponent by $3na-c'\log^2(1/a)+O(1)$ for some $c'>0$. This loss beats every power of $a$ after exponentiation. For $\delta\le|\theta|\le\pi$ the real part is at most $na+O(1)$ by analyticity away from the cut. Both integrals are negligible compared with the central contribution. Since $[w^n]\mathcal H=2^n\E V_n$, this proves \eqref{sharp}.
\end{proof}

Order the $2n$ endpoints and retain only their interval labels. Each word with two copies of each label is equally likely. The decreasing permutation is a linear extension exactly when the word contains no subsequence $i,i,j,j$ with $i<j$. If $a_n$ counts the admissible words, then $\E V_n=2^na_n/(2n)!$. Reverse the labels by $i\mapsto n+1-i$ and denote the first and second occurrences of each new label $j$ by $A_j$ and $B_j$. Admissibility says precisely that $A_i$ precedes $B_j$ whenever $i\le j$. Crossley posed this counting problem and Woods gave a recurrence \cite{CW}. The first values, starting at $n=0$, are $1,1,5,57,1145,35505$. In particular,
\[
\sum_{n\ge0}\frac{2^n a_n}{(2n)!}=\e^{\pi/2}.
\]
Equivalently, writing $A_i=i$ and $B_j=n+j$, the resulting permutation has no inversion whose values differ by at least $n$. Applying the cycle correspondence of Gao and Kitaev \cite[Theorem~7]{GK} with $k=n+1$ to the inverse permutation shows that $a_n$ also counts permutations of $[2n]$ for which the largest and smallest entries of each cycle differ by less than $n$ when $n\ge2$. The same conclusion is immediate for $n=1$.

\end{document}